\documentclass[11pt]{article}
\usepackage[letterpaper,textwidth=6.25in,textheight=9in,centering]{geometry}
\usepackage[T1]{fontenc}
\usepackage{lmodern}
\usepackage{amsmath,amssymb,amsthm}
\usepackage{microtype}
\usepackage[hidelinks]{hyperref}
\hypersetup{pdftitle={The spectrum of cube decompositions of complete graphs},pdfsubject={Manuscript draft}}
\newtheorem{theorem}{Theorem}
\newtheorem{lemma}[theorem]{Lemma}
\newtheorem{corollary}[theorem]{Corollary}
\newcommand{\F}{\mathbb F_2}
\newcommand{\rk}{\operatorname{rank}}
\newcommand{\spn}[1]{\langle #1\rangle}
\newcommand{\Qdiv}{Q_d\mid}
\title{The spectrum of cube decompositions of complete graphs}
\author{\normalsize Manuscript draft\\[-1pt]
\small Saad I. El-Zanati}
\date{}
\begin{document}
\maketitle
\begin{abstract}
Let $Q_d$ denote the $d$-dimensional cube. Necessary and sufficient
conditions for the existence of a $Q_d$-decomposition of $K_n$ have
been established when $n$ is odd or $d$ is even, and the spectrum is
known for several odd dimensions. We show that if $d\geq7$ is odd
and $n$ is a positive integer satisfying $n\equiv0\pmod{2^d}$ and
$n\equiv1\pmod d$, then $Q_d\mid K_n$. Together with earlier results,
this determines the spectrum for every positive integer $d$. 
These results were obtained through extensive use of ChatGPT (OpenAI).

\end{abstract}

\section{Introduction}

For graphs $G$ and $H$, we write $H\mid G$ if the edges of $G$ can be
partitioned into subgraphs isomorphic to $H$. We denote an edge-disjoint
union of graphs by $G_1+\cdots+G_t$. As usual, $K_n$ denotes the complete
graph of order $n$, and $K_{m,n}$ denotes the complete bipartite graph
with parts of cardinalities $m$ and $n$. For $m\leq n$, let
$K_n\setminus K_m$ denote the graph obtained from $K_n$ by deleting all
edges within a specified set of $m$ vertices, called the hole.

The $d$-cube $Q_d$ has as its vertices the elements of $\F^d$, with two
vertices adjacent precisely when they differ in one coordinate. Since
$Q_d$ is $d$-regular and has $2^d$ vertices and $d2^{d-1}$ edges, the
conditions
\begin{equation}\label{eq:necessary}
 n\geq 2^d,\qquad d\mid n-1,\qquad
 d2^{d-1}\mid \binom n2
\end{equation}
are necessary for $\Qdiv K_n$ when $n>1$.

The problem of determining the orders of complete graphs divisible by
$Q_d$ was raised by Kotzig \cite{Kotzig79}. Kotzig \cite{Kotzig81} showed
that $Q_d$ admits an $\alpha$-valuation and established the sufficiency of
\eqref{eq:necessary} when $n$ is odd (and hence for every even $d$).
The case $d=3$ was settled by
Mah\'eo \cite{Maheo}, and the case $d=5$ by Bryant et al.\
\cite{Bryant5}. Related results on complete bipartite graphs and
generalized cubes appear in \cite{Bryant94,EV96,EPV98,EV00}. In
\cite{EV06}, El-Zanati and Vanden Eynden established, for each odd $d$,
an infinite arithmetic progression of even orders $n$ for which
$\Qdiv K_n$. Buratti showed that if $d$ is odd, $e\geq d$ and
$2^e\equiv1\pmod d$, then $\Qdiv K_{2^e(1+td2^d)}$ for every
nonnegative integer $t$ (see \cite[Theorem~5.2]{Survey}, where the
result is attributed to a private communication). Wilson's
theorem \cite{Wilson} gives sufficiency for all sufficiently
large orders satisfying \eqref{eq:necessary}.

More recently, Huang \cite{Huang} established the spectrum for
$d\in\{7,9,21,27\}\cup\{2^s-1:s\geq3\}$. His sufficient
condition (Theorem~7 of \cite{Huang}) uses extensions between
two powers of two as in \cite{EV06} and does not hold for every
odd $d$ (for example, $d=11$). In contrast, we use factors on
four groups to extend the smallest admissible even order by
exactly $d2^d$ vertices for every odd $d\geq7$.

Our purpose is to establish the following result.
\begin{theorem}\label{thm:main}
Let $d$ and $n$ be positive integers with $n>1$. Then $\Qdiv K_n$ if
and only if \eqref{eq:necessary} holds.
\end{theorem}

If \eqref{eq:necessary} holds and $n$ is odd, then
$n\equiv1\pmod{d2^d}$. If $n$ is even, then $d$ is odd,
$n\equiv0\pmod{2^d}$, and $n\equiv1\pmod d$. Thus, in view of the
results cited above and the trivial case $d=1$, it suffices to consider
odd $d\geq7$ and even $n$.

\section{Preliminaries}

Let $V_m=\F^m$, and for $S\subseteq V_m$ let $\spn{S}$ denote the
subspace generated by $S$. For $D\subseteq V_m\setminus\{0\}$,
let $G(V_m,D)$ have vertex set $V_m$ and edge set
\[
 \bigl\{\{x,x+b\}:x\in V_m,\ b\in D\bigr\}.
\]
We use the following observation from \cite{EPV98,EV06}.

\begin{lemma}\label{lem:cayley}
If $D$ is a linearly independent $d$-set in $V_m$, then
$G(V_m,D)$ is a $Q_d$-factor of $K_{2^m}$.
\end{lemma}

\begin{proof}
The components of $G(V_m,D)$ are on the cosets of $\spn D$ in $V_m$.
On each coset, taking the elements of $D$ as coordinate directions
gives a copy of $Q_d$.
\end{proof}

We shall also use a theorem of Horn \cite{Horn}. A finite set $S$ of
nonzero vectors can be partitioned into $k$ linearly independent sets
if and only if
\[
 |T|\leq k\rk(T)\qquad\text{for each }T\subseteq S,
\]
where $\rk(T)=\dim\spn T$. If $|S|=kd$, these sets can be chosen to
have cardinality $d$. Indeed, given such a partition, if two parts
have sizes differing by at least two, an element of the larger part
lies outside the span of the smaller part. Moving this element to the
smaller part preserves independence and decreases the sum of the
squares of the part sizes. Repeating this operation yields a partition
into $d$-sets.

Throughout the rest of the paper, let $d\geq7$ be odd, let $N=2^d$,
and let $W=V_d$.

\begin{lemma}\label{lem:partition}
Let $d\mid |S|$.
\begin{enumerate}
\item[(a)] If $S\subseteq \{1\}\times W$ and $|S|\geq N/3$, then
$S$ can be partitioned into linearly independent $d$-sets of
$V_1\oplus W$.
\item[(b)] If $S\subseteq W\setminus\{0\}$ and $|S|\geq 2N/3$, then
$S$ can be partitioned into linearly independent $d$-sets of $W$.
\end{enumerate}
\end{lemma}

\begin{proof}
Put $k=|S|/d$ and let $T$ be a nonempty subset of $S$ of rank $s$.
If $s\geq d$, then $|T|\leq kd\leq ks$. Suppose $1\leq s\leq d-1$.

In (a), projection of $\spn T$ onto $V_1$ is surjective. Consequently
$|T|\leq 2^{s-1}$. As $2^{s-1}/s$ is nondecreasing for positive
integers $s$, we have
\[
 \frac{|T|}{s}\leq \frac{2^{d-2}}{d-1}
 =\frac{N}{4(d-1)}\leq\frac{N}{3d}\leq k.
\]
In (b), $|T|\leq 2^s-1$, and similarly
\[
 \frac{|T|}{s}\leq\frac{2^{d-1}}{d-1}
 =\frac{N}{2(d-1)}\leq\frac{2N}{3d}\leq k.
\]
The assertion follows from Horn's theorem and the preceding
observation about the sizes of the parts.
\end{proof}

We regard a set of $N$ vertices as a copy of $W$ and call such a set
a group. For distinct groups $X$ and $Y$ and each $b\in W$, denote by
$M_b(X,Y)$ the matching with edges
\[
 \{(X,x),(Y,x+b)\},\qquad x\in W.
\]
The $N$ matchings so obtained partition the edges between $X$ and
$Y$. For $b\in W\setminus\{0\}$, let $M_b(X,X)$ be the
1-factor of $K_N$ on $X$ with edges
$\{(X,x),(X,x+b)\}$, $x\in W$ (each unordered pair taken once).
These $N-1$ matchings partition the edges within $X$.

There are two ways in which we shall use Lemma~\ref{lem:cayley}.
For two groups $X,Y$, identify their union with $V_1\oplus W$.
A direction $(1,b)$ gives $M_b(X,Y)$, and a direction $(0,b)$,
$b\ne0$, gives $M_b(X,X)+M_b(Y,Y)$.

For four distinct groups $A,B,C,R$, identify their union with
$V_2\oplus W$, labeling the groups by $0,p,q,p+q$, respectively,
where $p,q$ form a basis of $V_2$. A direction $(p,b)$ gives
$M_b(A,B)+M_b(C,R)$, and a direction $(q,b)$ gives
$M_b(A,C)+M_b(B,R)$. In either setting, any $d$ independent
directions give a $Q_d$-factor on the union of the groups.

\begin{lemma}\label{lem:greedy}
Let $U$ be a vector space over $\F$, let $p\in U$, and let $D$ be
a linearly independent set of fewer than $d$ elements of $U\oplus W$.
If $p\ne0$, or if some element of $D$ has nonzero projection onto
$U$, then at most $N/4$ elements of $\{p\}\times W$ are in
$\spn D$.
\end{lemma}

\begin{proof}
If the intersection in question is nonempty and either hypothesis
holds, the projection of $\spn D$ onto $U$ has rank at least one.
The intersection is a coset of its kernel, which has dimension at
most $d-2$. The result follows.
\end{proof}

Let $r$ be the remainder on dividing $N$ by $d$, and let $a$ be the
integer with $1\leq a\leq d-1$ and $ar\equiv1\pmod d$.
These integers exist since $d$ is odd. Set
\[
 h=d+r,\qquad \Delta=(d-1)^2,\qquad M=2\Delta.
\]
We shall make repeated use of the inequalities
\begin{equation}\label{eq:bounds}
 h+M\leq\frac{2N}{3},\qquad
 M+d-1\leq\frac{2N}{3},\qquad
 \Delta+1\leq\frac N3.
\end{equation}
Indeed, $h\leq2d-1$, and for $d\geq7$ we have
$2(d-1)^2+2d-1\leq 2^{d+1}/3$. This last inequality holds
for $d=7$, and the expression on the left grows by a
factor less than two when $d$ is increased by one: if
$f(d)=2(d-1)^2+2d-1$, then $2f(d)-f(d+1)=2d^2-6d+1>0$.
The first inequality in \eqref{eq:bounds} thus holds.
The second follows since $h\geq d-1$, and the third follows
since $M=2\Delta$ and $h\geq2$:
\[
 \Delta+1\leq\frac{N}{3}-\frac h2+1\leq\frac{N}{3}.
\]

\section{Decompositions on groups}

We first show how the matchings left between groups can be made
divisible by $Q_d$. The assumption concerning the degrees in the
following lemma is used only at the end of the proof.

\begin{lemma}\label{lem:absorb}
Let $1\leq t\leq d$, and let $G$ have vertex set the union of $t$
groups. Suppose the edges within each group form a complete graph,
and the edges between any two groups are the union of at least
$N-M$ of the matchings defined above. If the degree of every vertex
of $G$ is a multiple of $d$, then $\Qdiv G$.
\end{lemma}

\begin{proof}
Consider each pair of distinct groups $X,Y$ in turn. Let $m$ be the
number of matchings between $X$ and $Y$, and let $s$ be the remainder
on dividing $m$ by $d$. If $s=0$, we do nothing at this stage.
Otherwise, identifying $X\cup Y$ with $V_1\oplus W$, we choose
$s$ independent directions of the form $(1,b)$, with $M_b(X,Y)$
available. There are at least $N-M$ available choices of $b$, and
at most $N/4$ are excluded at each step by Lemma~\ref{lem:greedy}.
Hence the choice can be made.

We extend the set of $s$ directions to an independent $d$-set by
choosing $d-s$ directions of the form $(0,b)$, requiring that
$M_b(X,X)$ and $M_b(Y,Y)$ both be available. For each group, this
operation is performed on at most $t-1\leq d-1$ pairs, and at
most $d-1$ internal matchings are used in each operation. Thus at
most $\Delta$ internal matchings of each group need be used.
Of the $N$ possible values of $b$, at most $2\Delta$ are
excluded by prior use of an internal matching and at most $N/4$
by the independence requirement. The latter bound also excludes
$b=0$ (since $s>0$). By \eqref{eq:bounds}, the sum of these
bounds is less than $N$. This proves that the extension can be
made. Lemma~\ref{lem:cayley} now gives a $Q_d$-factor on
$X\cup Y$, which we remove.

Once this has been done for all pairs, the number of remaining
matchings between any two groups is a multiple of $d$ and is
at least
\[
 N-M-(d-1)\geq N/3.
\]
By Lemma~\ref{lem:partition}(a) and Lemma~\ref{lem:cayley},
their union is divisible by $Q_d$. We remove all such matchings.

The graph left within any group is regular, and its degree, which
is the number of its remaining matchings, is divisible by $d$.
This follows from the hypothesis on the degrees of $G$ and the
fact that every removed copy of $Q_d$ is $d$-regular. The number of
these matchings is at least
\[
 N-1-\Delta\geq 2N/3.
\]
The result now follows from Lemma~\ref{lem:partition}(b)
and Lemma~\ref{lem:cayley}.
\end{proof}

\begin{corollary}\label{cor:base}
$\Qdiv K_{aN}$.
\end{corollary}

\begin{proof}
Partition the vertices into $a$ groups and apply
Lemma~\ref{lem:absorb}, noting that $a\leq d-1$ and
$aN-1\equiv ar-1\equiv0\pmod d$.
\end{proof}

It remains to add $d$ groups to the $a$ groups of
Corollary~\ref{cor:base}. The next construction uses factors
on either two or four groups so as to take a prescribed number
of matchings between the old groups and the new groups,
without using any edges within the old groups.

\begin{lemma}\label{lem:hole}
$\Qdiv K_{(a+d)N}\setminus K_{aN}$.
\end{lemma}

\begin{proof}
Let $A_1,\ldots,A_a,B_1,\ldots,B_d$ be groups, where the union of
the $A_j$ is the hole. We will first construct factors that
together use exactly $h$ matchings between each $A_j$ and $B_i$,
and at most $M$ matchings between any two distinct $B_i$,
using no other edges.

Fix a group $A=A_j$. Consider the interval $[0,dh)$ and its
two partitions into half-open intervals,
\[
 I_i=[(i-1)h,ih),\quad 1\leq i\leq d,
 \qquad
 J_k=[(k-1)d,kd),\quad 1\leq k\leq h.
\]
Associate $I_i$ with $B_i$. Since $h>d$, each $J_k$ meets
one or two of the $I_i$. Since $\gcd(h,d)=1$, each of the $d-1$
internal boundaries of the $I_i$ is interior to a distinct
$J_k$. We associate one factor with each $J_k$ as follows.

If $J_k\subseteq I_i$, use a factor on $A,B_i$ with $d$
independent directions of the form $(1,b)$ in $V_1\oplus W$.

If $J_k$ meets $I_i$ and $I_{i+1}$, let $u=|J_k\cap I_i|$
denote the length of the first intersection. Then $u$ and
$d-u$ are positive integers. Put
\[
 R_i=\begin{cases}
 B_d,&1\leq i\leq d-2,\\
 B_1,&i=d-1.
 \end{cases}
\]
Use a factor on $A,B_i,B_{i+1},R_i$, with $u$ directions of
the form $(p,b)$ and $d-u$ directions of the form $(q,b)$
in $V_2\oplus W$, where the four groups have respective labels
$0,p,q,p+q$.

The prescribed directions have the following effect on the
numbers of matchings used:
\begin{center}
\begin{tabular}{@{}lcl@{}}
Pair of groups & Number & Direction \\ \hline
$A,B_i$ & $u$ & $(p,b)$ \\
$B_{i+1},R_i$ & $u$ & $(p,b)$ \\
$A,B_{i+1}$ & $d-u$ & $(q,b)$ \\
$B_i,R_i$ & $d-u$ & $(q,b)$
\end{tabular}
\end{center}
Thus the factors associated with the $J_k$ use $h$ matchings
between $A$ and each $B_i$, as the lengths of the intersections
with $I_i$ sum to $h$.

In the factors for this $A$, a pair of new groups can occur
only as $\{B_i,R_i\}$ or $\{B_{i+1},R_i\}$ for some
$1\leq i\leq d-1$. By our choice of the $R_i$, each such
pair occurs at most twice: for $i\leq d-2$ these pairs
are incident with $B_d$, with only $\{B_1,B_d\}$ occurring
again at $i=d-1$; the other pair at $i=d-1$ is
$\{B_1,B_{d-1}\}$. Each occurrence uses at most $d-1$
matchings. Repeating the prescription for all $a$ old groups
therefore calls for at most
\[
 2a(d-1)\leq 2(d-1)^2=M
\]
matchings between any two new groups.

We verify that all the prescribed directions can in fact be
selected, with no repeated matching. In constructing a factor,
choose its directions one at a time, with the first coordinate
(or the first two coordinates) prescribed as above. A direction
in a two-group factor requires one matching between an old
and a new group. In a four-group factor it requires such a
matching and one between two new groups. The number of values
of $b$ excluded by prior use of these matchings is at most
$h+M$ in either case. By Lemma~\ref{lem:greedy}, at most
$N/4$ further values of $b$ are excluded by the linear
independence condition. As
\begin{equation*}
 h+M+N/4\leq 11N/12<N,
\end{equation*}
each direction can be chosen. Distinct directions in the same
factor cannot give the same matching: when their projections
agree their second coordinates differ, and when the projections
differ the pairs of groups differ. Lemma~\ref{lem:cayley}
gives all the required factors.

Remove these factors. The number of matchings left between
each $A_j$ and each $B_i$ is $N-h$, a multiple of $d$
and at least $N/3$ by \eqref{eq:bounds}. By
Lemma~\ref{lem:partition}(a) and Lemma~\ref{lem:cayley},
the graph consisting of these matchings is divisible by $Q_d$.
Remove these copies of $Q_d$ also.

The remaining edges are all on the union of the $B_i$. No
internal matching of a $B_i$ has yet been used, and between
any two $B_i$ at least $N-M$ matchings remain. Every new
vertex originally had degree $(a+d)N-1$, which is divisible
by $d$. Its remaining degree is therefore also divisible by
$d$. Applying Lemma~\ref{lem:absorb} with $t=d$ completes
the decomposition.
\end{proof}

\section{The spectrum}

\begin{proof}[Proof of Theorem~\ref{thm:main}]
Necessity follows from the degree, order and size of $Q_d$.
As noted in Section~1, for sufficiency it remains only to
consider odd $d\geq7$ and even $n$ satisfying
\eqref{eq:necessary}. Such an $n$ is of the form
\[
 n=(a+kd)N,\qquad k\geq0.
\]

Since $Q_d$ has an $\alpha$-valuation \cite{Kotzig81}, the
complete bipartite graph $K_{dN,dN}$ is divisible by $Q_d$
(by the bipartite decomposition result in \cite{EV96},
Theorem~4, with both multipliers equal to~2).

Partition the vertices of $K_n$ into a set $X$ of cardinality
$aN$ and sets $Y_1,\ldots,Y_k$, each of cardinality $dN$.
For a vertex set $Z$ let $K_Z$ denote the complete graph
on $Z$, and for disjoint sets $Z,Z'$ let $K_{Z,Z'}$ denote
the complete bipartite graph between them. We have
\[
 K_n=K_X+
 \sum_{i=1}^k\bigl(K_{X\cup Y_i}\setminus K_X\bigr)
 +\sum_{1\leq i<j\leq k}K_{Y_i,Y_j}.
\]
The first summand is divisible by $Q_d$ by
Corollary~\ref{cor:base}, the summands of the first sum
by Lemma~\ref{lem:hole}, and those of the last sum by the
bipartite result just cited. Hence $\Qdiv K_n$.
\end{proof}

\section*{Acknowledgment}

 This work was developed through an extended mathematical dialogue
between the "author" of this work and ChatGPT (OpenAI). ChatGPT contributed
substantially to the exploration of constructions, the development of
the four-group method, the formulation of proofs, computational
verification, and the preparation of the manuscript. 
The author who has worked on aspects of this spectrum problem for over 30 
years views himself as a facilitator of this work rather than a primary author. Mathematics research has changed dramatically with the recent capabilities of Artificial Intelligence. This work to meant  to meant to illustrate the power of these capabilities. The facilitating author
assumes full responsibility for the mathematical results and their
validity.

\end{document}